\documentclass[11pt,leqno]{amsart}

\usepackage[a4paper, right=20mm, left=20mm, top=25mm]{geometry}

\usepackage{microtype}

\usepackage{amsthm}
\usepackage[english]{babel}
\usepackage[utf8]{inputenc}
\usepackage{csquotes}
\usepackage{hyperref}
\usepackage{genyoungtabtikz}
\usepackage{amsmath}
\usepackage{amssymb}
\usepackage{mathtools}
\usepackage{enumitem}
\usepackage{tikz}
\usetikzlibrary{matrix,arrows,positioning}
\usepackage{tikz-cd}

\tikzset{
  symbol/.style={
    draw=none,
    every to/.append style={
      edge node={node [sloped, allow upside down, auto=false]{$#1$}}}
  }
}

\definecolor{fone}{RGB}{200,60,40}
\definecolor{ftwo}{RGB}{40,100,190}
\tikzset{
  lab/.style={inner sep=2pt, font=\small},
  dot/.style={circle, fill=black, inner sep=0pt, minimum size=4.5pt},
  f/.style={-stealth, line width=0.7pt, shorten >=2pt, shorten <=2pt},
  fa/.style={f, fone},
  fb/.style={f, ftwo},
}

\newcommand{\twobox}[2]{\gyoung(#1,#2)}
\newcommand{\onebox}[1]{\gyoung(#1)}

\numberwithin{equation}{section}
\numberwithin{figure}{section}

\theoremstyle{plain}
\newtheorem{Theorem}{Theorem}[section]
\newtheorem*{Theorem*}{Theorem}
\newtheorem{Lemma}[Theorem]{Lemma}
\newtheorem*{Lemma*}{Lemma}
\newtheorem{Proposition}[Theorem]{Proposition}
\newtheorem*{Proposition*}{Proposition}
\newtheorem{Corollary}[Theorem]{Corollary}

\newtheorem{thmalph}{Theorem}

\theoremstyle{definition}

\newtheorem*{Definition*}{Definition}
\newtheorem{Remark}[Theorem]{Remark}
\newtheorem{Example}[Theorem]{Example}  

\newcommand{\C}{\mathbb{C}}

\newcommand{\Z}{\mathbb{Z}}

\newcommand{\id}{\mathrm{id}}

\newcommand{\SL}{\mathrm{SL}}

\title[Highest weight components are Schubert bi-crystals]{Highest weight components\\of tensor product crystals\\are Schubert bi-crystals}

\author{Thomas Gerber}
\address{(T.G.) Institut Camille Jordan, Université Claude Bernard Lyon 1}
\email{gerber@math.univ-lyon1.fr}

\author{Jonathan Gruber}
\address{(J.G.) Chair of Algebra and Representation Theory, RWTH Aachen}
\email{gruber@art.rwth-aachen.de}

\date{\today}

\begin{document}

\begin{abstract}
	We show that the highest weight component of a tensor product crystal can be characterized as a union of products of Demazure crystals, after reversing arrows in one of the tensor factors.
	This provides a crystal lift of a character formula due to Brion--Polo and recovers a result of Lascoux--Schützenberger in type $\mathsf{A}_n$.
\end{abstract}

\maketitle

\section*{Introduction}

Let $G$ be a connected reductive algebraic group over $\C$, with root system $\Phi$ and weight lattice $X$.
The goal of this article is to give an equivalent characterization of the highest weight component of the tensor product of two irreducible $G$-crystals as a union of products of Demazure crystals.

Let $T \subseteq B \subseteq G$ be a maximal torus and Borel subgroup, and let $\Pi \subseteq \Phi^+ \subseteq \Phi$ be the corresponding base and positive system of $\Phi$.
Further let $W$ be the Weyl group of $G$ and let $w_0 \in W$ be the longest element.
We write $X^+ \subseteq X$ for the set of dominant weights with respect to $\Pi$.
For $\lambda \in X^+$, let $\mathcal{B}(\lambda)$ be the irreducible $G$-crystal of highest weight $\lambda$, and let $b_\lambda, b_{w_0\lambda} \in \mathcal{B}(\lambda)$ be its highest and lowest weight vectors, respectively.
Let
\[ \sigma_\lambda \colon \mathcal{B}(\lambda) \longrightarrow \mathcal{B}(-w_0 \lambda) \]
be the anti-isomorphism of crystals with $\sigma_\lambda(b_\lambda) = b_{-\lambda}$, and for $\lambda,\mu \in X^+$ consider the map
\[ \tau_{\lambda,\mu} = \id_{\mathcal{B}(\lambda)} \times \sigma_\mu \colon \quad \mathcal{B}(\lambda) \times \mathcal{B}(\mu) \longrightarrow \mathcal{B}(\lambda) \times \mathcal{B}(-w_0 \mu) . \]
Note that $\mathcal{B}(\lambda) \times \mathcal{B}(\mu)$ is a priori a $G \times G$-crystal, but also carries a canonical $G$-crystal structure via the Kashiwara tensor product of crystals (see \eqref{eq:Kashiwara_tensor_product} below), which we denote by $\mathcal{B}(\lambda) \otimes \mathcal{B}(\mu)$.
We write
\[ \mathcal{C}(\lambda,\mu) \subseteq \mathcal{B}(\lambda) \otimes \mathcal{B}(\mu) \]
for the highest weight component, that is, the unique connected component of the crystal $\mathcal{B}(\lambda) \otimes \mathcal{B}(\mu)$ that contains the vector $b_\lambda \otimes b_\mu$.

For $w \in W$ and $\lambda \in X^+$, we also write $\mathcal{B}_w(\lambda) \subseteq \mathcal{B}(\lambda)$ for the Demazure crystal with lowest weight $w\lambda$.
A \emph{Schubert crystal} is a union of Demazure crystals in an irreducible crystal.
For $\lambda,\mu \in X^+$, we consider the Schubert bi-crystal
\begin{equation}
\label{eq:Schubertbicrystal}
    \mathcal{M}(\lambda,\mu) \coloneqq \bigcup_{w \in W} \mathcal{B}_w(\lambda) \times \mathcal{B}_{ww_0}(\mu) . \tag{M}
\end{equation}
The main result of this article is the following equivalent characterization of the highest weight component $\mathcal{C}(\lambda,\mu)$ of $\mathcal{B}(\lambda) \otimes \mathcal{B}(\mu)$.

\begin{thmalph} \label{thm:main}
	For $\lambda,\mu \in X^+$, we have
	\[ \tau_{\lambda,\mu}\big( \mathcal{C}(\lambda,\mu) \big) = \mathcal{M}(\lambda,-w_0 \mu) . \]
\end{thmalph}

The theorem will be proven in Section \ref{sec:highestweightcomponent}, see in particular Corollary \ref{cor:main}.
It provides a crystal lift and a new independent proof of a character formula of Brion--Polo \cite[Corollary 19]{BrionPoloLargeSchubert}, as we explain in more detail in Section \ref{sec:BrionPolo}.
For $G = \SL_n(\C)$, Theorem \ref{thm:main} recovers a result of Lascoux--Schützenberger \cite{LascouxSchuetzenbergerKeys}, which provides a description in terms of key tableaux of the set of semistandard Young tableaux $T$ and $T'$ whose product $T * T'$ in the plactic monoid satisfies $\mathrm{shape}(T * T') = \mathrm{shape}(T) + \mathrm{shape}(T')$.
This is discussed in Section \ref{sec:keys}, where we also explain how the crystal isomorphism between $\mathcal{C}(\lambda,\mu)$ and $\mathcal{B}(\lambda,\mu)$ can be computed explicitly using the combinatorial $R$-matrix for column tableaux.

\subsection*{AI statement}

All of the results and proofs in this article were found and written by the authors without the use of AI.
Claude Opus 5.5 was used for computing examples and finding references.

\section{Demazure crystals and Demazure atoms}

In this section, we recall the definitions and properties of Demazure crystals and Demazure atoms, and we prove some preliminary results that will be needed for the proof of Theorem \ref{thm:main}.

We continue to use the notation from the introduction, in particular, $G$ is a reductive algebraic group with root system $\Phi$, simple roots $\Pi \subseteq \Phi$ and Weyl group $W$.
We fix a labeling $\Pi = \{ \alpha_i \mid i \in I \}$ of the simple roots and $S = \{ s_i \mid i \in I \}$ of the simple reflections in $W$.
Recall that a $G$-crystal is a finite set $\mathcal{B}$ with a weight function $\mathrm{wt} \colon \mathcal{B} \to X$ and with raising operators $e_i \colon \mathcal{B} \to \mathcal{B} \sqcup \{0\}$ and lowering operators $f_i \colon \mathcal{B} \to \mathcal{B} \sqcup \{0\}$ for $i \in I$, subject to certain axioms listed in \cite[Definition 1.2.1]{Kashiwara_crystal_Demazure}.
We only consider \emph{normal} $G$-crystals in the sense of \cite{Kashiwara_crystal_Demazure}, and so for $b \in \mathcal{B}$ and $i \in I$, we write
\[ \varepsilon_i(b) = \max\{ k \geq 0 \mid e_i^k b \neq 0 \} , \hspace{2cm} \varphi_i(b) = \max \{ k \geq 0 \mid f_i^k b \neq 0 \} . \]
For a subset $\mathcal{A}$ of $\mathcal{B}$, we define
\[ \mathcal{E}_i \mathcal{A} = \{ e_i^k b \mid b \in \mathcal{A} , k \geq 0 \} \setminus \{ 0 \} , \hspace{2cm} \mathcal{F}_i \mathcal{A} = \{ f_i^k b \mid b \in \mathcal{A} , k \geq 0 \} \setminus \{ 0 \} . \]
The $i$-root string of $b \in \mathcal{B}$ is the set $\mathcal{R}_i(b) = \mathcal{E}_i \{ b \} \cup \mathcal{F}_i \{ b \}$.

Recall that for $\lambda \in X^+$, we write $\mathcal{B}(\lambda)$ for the irreducible $G$-crystal of highest weight $\lambda$ and $b_\lambda,b_{w_0\lambda} \in \mathcal{B}(\lambda)$ for its highest and lowest weight vectors.
For an element $w \in W$ with reduced expression $w = s_{i_1} \cdots s_{i_n}$, the \emph{Demazure crystal} $\mathcal{B}_w(\lambda)$ is defined by
\[ \mathcal{B}_w(\lambda) = \mathcal{F}_{i_1} \cdots \mathcal{F}_{i_n} \{ b_\lambda \} , \]
see \cite[Proposition 3.2.3]{Kashiwara_crystal_Demazure}.
For $i \in I$, the definition implies that
\[ \mathcal{F}_i \mathcal{B}_w(\lambda) = \begin{cases} \mathcal{B}_{s_i w}(\lambda) & \text{if } s_i w > w , \\ \mathcal{B}_w(\lambda) & \text{if } s_i w < w . \end{cases} \]
The \emph{Demazure atom} $\mathcal{A}_w(\lambda)$ is defined by
\begin{equation}
\label{eq:atom_def}
    \mathcal{A}_w(\lambda) \coloneqq \mathcal{B}_w(\lambda) \setminus \Big( \bigcup_{u<w} \mathcal{B}_w(\lambda) \big) ,
\end{equation}
so that $\mathcal{B}_w(\lambda) = \bigsqcup_{u \leq w} \mathcal{A}_u(\lambda)$.
Writing $W_\lambda$ for the stabilizer of $\lambda$ in $W$, the Demazure atom is non-empty if and only if $w$ is the unique minimal element of the coset $w W_\lambda$,
and then $\mathcal{A}_w(\lambda)$ contains the unique vector of weight $w\lambda$ in $\mathcal{B}(\lambda)$.
For $i \in I$, we have
\begin{equation}
\label{eq:lowering_Demazure_atom}
	\mathcal{F}_i \mathcal{A}_w(\lambda) = \begin{cases} \mathcal{A}_w(\lambda) \cup \mathcal{A}_{s_i w}(\lambda) & \text{if } s_i w > w , \\ \mathcal{A}_w(\lambda) & \text{if } s_i w < w \end{cases}
\end{equation}
by \cite[Proposition 3.1.1]{Armon_atom_positivity}.

\begin{Remark}[Extremality of Demazure crystals]
\label{rem:extremality}
    For $\lambda \in X^+$, $w \in W$ and a root string $\mathcal{R} \subseteq \mathcal{B}(\lambda)$, the intersection $\mathcal{B}_w(\lambda) \cap \mathcal{R}$ is $\varnothing$ or $\mathcal{R}$ or $\{b\}$, where~$b$ is the unique vector of maximal weight in $\mathcal{R}$.
    More precisely, if $\mathcal{R} = \mathcal{R}_i(b')$ for some $i \in I$ and $b' \in \mathcal{B}(\lambda)$, then by \cite[Introduction]{Kashiwara_crystal_Demazure}, only the following cases are possible:
\begin{enumerate}
	\item $\mathcal{B}_w(\lambda) \cap \mathcal{R} = \varnothing$ and $\mathcal{B}_{s_iw}(\lambda) \cap \mathcal{R} = \varnothing$;
	\item $\mathcal{B}_w(\lambda) \cap \mathcal{R} = \{ b \}$ and $\mathcal{B}_{s_iw}(\lambda) \cap \mathcal{R} = \mathcal{R}$ and $w < s_i w$;
	\item $\mathcal{B}_w(\lambda) \cap \mathcal{R} = \mathcal{R}$ and $\mathcal{B}_{s_iw}(\lambda) \cap \mathcal{R} = \mathcal{R}$.
\end{enumerate}
This property of Demazure crystals is called \emph{extremality}, see \cite{AssafDranowskiGonzales_extremal_Demazure}.
\end{Remark}

We now establish some additional properties of Demazure crystals and Demazure atoms, which will be needed for the proof of our main result.

\begin{Lemma}
\label{lem:Demazure_atom_root_string}
	Let $\lambda \in X^+$, $w \in W$ and $i \in I$ such that $s_i w > w$.
	For $b \in \mathcal{A}_w(\lambda)$ with $e_i b \neq 0$, we have
	\[ \mathcal{R}_i(b) \subseteq \mathcal{A}_w(\lambda) . \]
\end{Lemma}
\begin{proof}
	We first show that $e_i^k b \in \mathcal{A}_w(\lambda)$ for all $k \geq 0$ such that $e_i^k b \neq 0$.
	To that end, note that $e_i^k b \in \mathcal{B}_w(\lambda)$, since Demazure crystals are stable under the raising operators, and therefore $e_i^k b \in \mathcal{A}_u(\lambda)$ for some $u \leq w$.
	Using \eqref{eq:lowering_Demazure_atom}, it follows that
	\[ b = f_i^k e_i^k b \in \mathcal{F}_i \mathcal{A}_u(\lambda) = \begin{cases} \mathcal{A}_u(\lambda) \cup \mathcal{A}_{s_i u}(\lambda) & \text{if } s_i u > u , \\ \mathcal{A}_u(\lambda) & \text{if } s_i u < u . \end{cases} \]
	In either case, the assumptions that $s_i w > w$ and $b \in \mathcal{A}_w(\lambda)$ imply that $u = w$, and so $e_i^k b \in \mathcal{A}_w(\lambda)$.
	As a consequence, we also get that $\mathcal{R}_i(b) \subseteq \mathcal{F}_i \mathcal{A}_w(\lambda) = \mathcal{A}_w(\lambda) \cup \mathcal{A}_{s_i w}(\lambda)$.
	Furthermore, since $b \in \mathcal{A}_w(\lambda)$ and $e_i b \in \mathcal{A}_w(\lambda)$, the extremality of Demazure crystals implies that $\mathcal{R}_i(b) \subseteq \mathcal{B}_w(\lambda)$.
	We conclude that
	\[ \mathcal{R}_i(b) \subseteq \mathcal{B}_w(\lambda) \cap \big( \mathcal{A}_w(\lambda) \cup \mathcal{A}_{s_i w}(\lambda) \big) = \mathcal{A}_w(\lambda) \]
	(using again that $s_i w > w$), as claimed.
\end{proof}

\begin{Lemma}
\label{lem:Demazure_crystal_top_of_root_string}
	Let $\lambda \in X^+$, $w \in W$ and $i \in I$ such that $s_i w < w$.
	For all $b \in \mathcal{B}_w(\lambda)$, we have
	\[ e_i^{\varepsilon_i(b)} b \in \mathcal{B}_{s_i w}(\lambda) . \]
\end{Lemma}
\begin{proof}
	By the definition of Demazure crystals, we have $\mathcal{B}_w(\lambda) = \mathcal{F}_i \mathcal{B}_{s_iw}(\lambda)$.
	Let $b' \in \mathcal{B}_{s_i w}(\lambda)$ and $k \geq 0$ such that $b = f_i^k b'$.
	Then we also have $e_i^k b = b' \in \mathcal{B}_{s_i w}(\lambda)$ and $\varepsilon_i(b) \geq k$, and since Demazure crystals are stable under the raising operators (see \cite[Proposition 3.2.3]{Kashiwara_crystal_Demazure}), it follows that
	\[ e_i^{\varepsilon_i(b)} b = e_i^{\varepsilon_i(b)-k} b' \in \mathcal{B}_{s_i w}(\lambda) , \]
	as claimed.
\end{proof}

\begin{Lemma}
\label{lem:atom_raising_zero}
	Let $w \in W$ and $b \in \mathcal{A}_w(\lambda)$.
	If $e_i b = 0$ for some $i \in I$, then $w < s_i w$.
\end{Lemma}
\begin{proof}
	Suppose for a contradiction that $s_i w < w$.
	Then we have
	\[ \mathcal{A}_w(\lambda) = \mathcal{F}_i \mathcal{A}_{s_i w}(\lambda) \setminus \mathcal{A}_{s_i w}(\lambda) \]
	by \eqref{eq:lowering_Demazure_atom}, and it follows that $b = f_i^k b'$ for some $b' \in \mathcal{A}_{ws_i}(\lambda)$ and $k>0$.
	This implies that $0 \neq b' = e_i^k b$, contradicting the assumption that $e_i b = 0$.
\end{proof}

\section{Highest weight components and Schubert bi-crystals}
\label{sec:highestweightcomponent}

In this section, we prove our main result (Theorem \ref{thm:main}) describing the highest weight components of tensor product crystals in terms of Schubert bi-crystals $\mathcal{M}(\lambda,\mu)$ defined in \eqref{eq:Schubertbicrystal}.
We start by recalling the Kashiwara tensor product of crystals.
For crystals $\mathcal{B}$ and $\mathcal{B}'$, the tensor product crystal is the cartesian product $\mathcal{B} \otimes \mathcal{B}' = \mathcal{B} \times \mathcal{B}'$, with elements denoted by $b \otimes b' = (b,b')$ for $b \in \mathcal{B}$ and $b' \in \mathcal{B}'$, and with the crystal operators defined by
\begin{equation}
\label{eq:Kashiwara_tensor_product}
	\begin{aligned}
	e_i( b \otimes b' ) & = \begin{cases} b \otimes e_i b' & \text{if } \varepsilon_i(b) \leq \varphi_i(b') , \\ e_i b \otimes b' & \text{if } \varepsilon_i(b) > \varphi_i(b') , \end{cases} \\
	f_i( b \otimes b' ) & = \begin{cases}  b \otimes f_i b' & \text{if } \varepsilon_i(b) < \varphi_i(b') , \\ f_i b \otimes b' & \text{if } \varepsilon_i(b) \geq \varphi_i(b') . \end{cases}
\end{aligned}
\end{equation}
We use the convention of \cite{BumpSchillingCrystalBases}, which is opposite to Kashiwara's convention from \cite{KashiwaraCrystalBasesEnveloping}.

Recall that for $\lambda,\mu \in X^+$, we write $\mathcal{C}(\lambda,\mu)$ for the connected component of $\mathcal{B}(\lambda) \otimes \mathcal{B}(\mu)$ containing the vector $b_\lambda \otimes b_\mu$.
There is a unique isomorphism of crystals
\[ \psi_{\lambda,\mu} \colon \mathcal{B}(\lambda+\mu) \xrightarrow{~\sim~} \mathcal{C}(\lambda,\mu) , \]
and for $w \in W$, we write $\mathcal{C}_w(\lambda,\mu) = \psi_{\lambda,\mu} \, \mathcal{B}_w(\lambda+\mu)$.

\begin{Proposition} \label{prop:CinM}
    For $\lambda,\mu \in X^+$ and $w \in W$, we have
    \[ \tau_{\lambda,\mu}\big( \mathcal{C}_w(\lambda,\mu) \big) \subseteq \bigcup_{u \leq w} \mathcal{B}_u(\lambda) \times \mathcal{B}_{uw_0}( -w_0\mu ) . \]
    In particular, we have $\tau_{\lambda,\mu}\big( \mathcal{C}(\lambda,\mu) \big) \subseteq \mathcal{M}(\lambda,-w_0\mu)$.
\end{Proposition}
\begin{proof}
    We prove the claim by induction on $\ell(w)$.
	For $w = e$, we have $\mathcal{C}_e(\lambda,\mu) = \{ b_\lambda \otimes b_\mu \}$ and therefore
	\[ \tau_{\lambda,\mu}( \mathcal{C}_e(\lambda,\mu) ) = \{ b_\lambda \otimes b_{-\mu} \} \subseteq \mathcal{B}_e(\lambda) \times \mathcal{B}_{w_0}(-w_0\mu) . \]
	Now let $w \in W$ and $i \in I$ such that $w < s_i w$, and note that $\mathcal{C}_{s_iw}(\lambda,\mu) = \mathcal{F}_i \mathcal{C}_w(\lambda,\mu)$.
	For $b \in \mathcal{B}$ and $b' \in \mathcal{B}'$ with $b \otimes b' \in \mathcal{C}_w(\lambda,\mu)$, we may assume by induction that
	\[ \tau_{\lambda,\mu}(b \otimes b') \in \bigcup_{u \leq w} \mathcal{B}_u(\lambda) \times \mathcal{B}_{uw_0}(-w_0\mu) . \]
	Let $u \in W$ be the unique element with $b \in \mathcal{A}_u(\lambda)$.
	Then we have $u \leq w$ and $\sigma_\mu(b') \in \mathcal{B}_{uw_0}(-w_0\mu)$.
	We further write $m = \varphi_i(b') - \varepsilon_i(b)$ and note that
	\[ f_i^k ( b \otimes b' ) = \begin{cases} b \otimes f_i^k b' & \text{if } k \leq m \\ f_i^{k-m} b \otimes f_i^m b' & \text{if } k>m . \end{cases} \]
	In order to show that
	\begin{equation} \label{eq:root_string_in_union_of_products_of_Demazure_crystals}
		\tau_{\lambda,\mu}\big( f_i^k(b \otimes b') \big) \in \bigcup_{u \leq s_i w} \mathcal{B}_u(\lambda) \times \mathcal{B}_{uw_0}(-w_0\mu) ,
	\end{equation}
	we distinguish the following cases.
	\begin{enumerate}
		\item If $k \leq m$ then $\sigma_\mu( f_i^k b' ) = e_i^k \sigma_\mu(b') \in \mathcal{B}_{uw_0}(-w_0\mu)$, since Demazure crystals are stable under the raising operators, and it follows that
		\[ \tau_{\lambda,\mu}\big( f_i^k ( b \otimes b' ) \big) = b \otimes \sigma_\mu( f_i^k b' ) \in \mathcal{A}_u(\lambda) \times \mathcal{B}_{uw_0}(-w_0\mu) . \]
		\item If $k > m$ and $s_i u < u$, then we have $\sigma_\mu( f_i^m b' ) \in \mathcal{B}_{uw_0}(-w_0\mu)$, as in case (1), and $f_i^{k-m} b \in \mathcal{A}_u(\lambda)$ because $\mathcal{F}_i \mathcal{A}_u(\lambda) = \mathcal{A}_u(\lambda)$.
		This implies that
		\[ \tau_{\lambda,\mu}\big( f_i^k ( b \otimes b' ) \big) = f_i^{k-m} b \otimes \sigma_\mu( f_i^m b' ) \in \mathcal{A}_u(\lambda) \times \mathcal{B}_{uw_0}(-w_0\mu) . \]
		\item If $k > m$ and $\varepsilon_i(b) > 0$ and $s_i u > u$, then we have $e_i b \neq 0$ and therefore $f_i^{k-m} b \in \mathcal{A}_u(\lambda)$ by Lemma \ref{lem:Demazure_atom_root_string}.
		As in case (1), we further have $\sigma_\mu( f_i^m b' ) \in \mathcal{B}_{uw_0}(-w_0\mu)$, and it follows that
		\[ \tau_{\lambda,\mu}\big( f_i^k ( b \otimes b' ) \big) = f_i^{k-m} b \otimes \sigma_\mu( f_i^m b' ) \in \mathcal{A}_u(\lambda) \times \mathcal{B}_{uw_0}(-w_0\mu) . \]
		\item If $k>m$ and $\varepsilon_i(b) = 0$ and $s_i u > u$, then we also have $m = \varphi_i(b') = \varepsilon_i( \sigma_\mu b' )$ and $s_i u w_0 < u w_0$, so Lemma \ref{lem:Demazure_crystal_top_of_root_string} implies that
		\[ \sigma_\mu( f_i^m b' ) = e_i^m \sigma_\mu(b') \in \mathcal{B}_{s_iuw_0}(-w_0\mu) . \]
		We further have $f_i^{k-m} b \in \mathcal{A}_u(\lambda) \cup \mathcal{A}_{s_iu}(\lambda) \subseteq \mathcal{B}_{s_i u}(\lambda)$ because $\mathcal{F}_i \mathcal{A}_u(\lambda) = \mathcal{A}_u(\lambda) \cup \mathcal{A}_{s_iu}(\lambda)$, and it follows that
		\[ \tau_{\lambda,\mu}\big( f_i^k ( b \otimes b' ) \big) = f_i^{k-m} b \otimes \sigma_\mu( f_i^m b' ) \in \mathcal{B}_{s_iu}(\lambda) \times \mathcal{B}_{s_i u w_0}(-w_0\mu) . \]
		Note that $s_i u \leq s_i w$, by the lifting property of the Bruhat order.
	\end{enumerate}
	In all of the four cases above, we have \eqref{eq:root_string_in_union_of_products_of_Demazure_crystals}, and it follows that
	\[ \tau_{\lambda,\mu}\big( \mathcal{C}_{s_i w}(\lambda,\mu) \big) = \tau_{\lambda,\mu}\big( \mathcal{F}_i \mathcal{C}_w(\lambda,\mu) \big) \subseteq \bigcup_{u \leq s_i w} \mathcal{B}_u(\lambda) \times \mathcal{B}_{uw_0}(-w_0\mu) . \]
	This proves the claim for all $w \in W$ by induction on $\ell(w)$.
    For $w = w_0$, we obtain
    \[ \tau_{\lambda,\mu}\big( \mathcal{C}(\lambda,\mu) \big) = \tau_{\lambda,\mu}\big( \mathcal{C}_{w_0}(\lambda,\mu) \big) \subseteq \bigcup_{w \in W} \mathcal{B}_w(\lambda) \times \mathcal{B}_{ww_0}(-w_0\mu) = \mathcal{M}(\lambda,-w_0\mu) , \]
    as required.
\end{proof}

In order to prove Theorem \ref{thm:main}, it now remains to establish the inclusion $\mathcal{M}(\lambda,-w_0\mu) \subseteq \tau_{\lambda,\mu}\big( \mathcal{C}(\lambda,\mu) \big)$.
We will prove this as a corollary of the two following propositions.

\begin{Proposition}
\label{prop:M_unique_maximal_vector}
	Let $b \in \mathcal{B}(\lambda)$ and $b' \in \mathcal{B}(\mu)$ such that $\tau_{\lambda,\mu}(b \otimes b') \in \mathcal{M}(\lambda,-w_0\mu)$.
	If $b \otimes b'$ is a maximal vector in $\mathcal{B}(\lambda) \otimes \mathcal{B}(\mu)$, then $b = b_\lambda$ and $b' = b_\mu$.
\end{Proposition}
\begin{proof}
	If $b \otimes b'$ is a maximal vector in $\mathcal{B}(\lambda) \otimes \mathcal{B}(\mu)$, then by \eqref{eq:Kashiwara_tensor_product}, the vector $b'$ is maximal in $\mathcal{B}(\mu)$ (hence $b' = b_\mu$), and we have
	\[ \varepsilon_i(b) \leq \varphi_i(b_\mu) = (\mu,\alpha_i^\vee) \]
	for all $i \in I$.
	Let $w \in W$ such that $b \otimes b_{-\mu} = \tau_{\lambda,\mu}(b \otimes b_\mu) \in \mathcal{A}_w(\lambda) \times \mathcal{B}_{ww_0}(-w_0\mu)$.
	As $-w\mu = ww_0(-w_0\mu)$ is the lowest weight of $\mathcal{B}_{ww_0}(-w_0\mu)$, we obtain $-\mu \leq -w\mu \leq -\mu$ and $w\mu = \mu$, so $w \in W_\mu$ (the stabilizer of $\mu$ in $W$).
	Now let us write $J = \{i \in I \mid (\mu,\alpha_i^\vee) = 0 \}$, so that $W_\mu = \langle J \rangle$.
	For $i \in J$, we have 
	\[ \varepsilon_i(b) \leq (\mu,\alpha_i^\vee) = 0 , \]
	and therefore $e_i b = 0$.
	Further note that $\lambda - \mathrm{wt}(b) \in \sum_{i \in J} \Z \alpha_i$ because $b \in \mathcal{A}_w(\mu)$ and $w \in W_\mu = \langle J \rangle$.
	For $i \in I \setminus J$, this implies that $\mathrm{wt}(b) + \alpha_i \nleq \lambda$, and therefore $e_i b = 0$.
	We conclude that $e_i b = 0$ for all $i \in I$, and so $b = b_\lambda$, as required.
\end{proof}

\begin{Proposition}
\label{prop:M_raising_operators}
	Let $b \in \mathcal{B}(\lambda)$ and $b' \in \mathcal{B}(\mu)$ such that $\tau_{\lambda,\mu}(b \otimes b') \in \mathcal{M}(\lambda,-w_0\mu)$.
	For all $i \in I$, we have
	\[ \tau_{\lambda,\mu}\big( e_i ( b \otimes b') \big) \in \mathcal{M}(\lambda,-w_0\mu) \cup \{ 0 \} . \]
\end{Proposition}
\begin{proof}
	Let $w \in W$ such that $b \otimes \sigma_\mu b' = \tau_{\lambda,\mu}( b \otimes b' ) \in \mathcal{A}_w(\lambda) \otimes \mathcal{B}_{ww_0}(-w_0\mu)$, and recall from \eqref{eq:Kashiwara_tensor_product} that
	\[ e_i( b \otimes b' ) = \begin{cases} b \otimes e_i b' & \text{if } \varepsilon_i(b) \leq \varphi_i(b') , \\ e_i b \otimes b' & \text{if } \varepsilon_i(b) > \varphi_i(b') , \end{cases} \]
	First suppose that $\varepsilon_i(b) > \varphi_i(b')$ and that $e_i b \neq 0$.
	As Demazure crystals are stable under the raising operators, we have $e_i b \in \mathcal{B}_w(\lambda)$, and therefore
	\[ \tau_{\lambda,\mu}\big( e_i(b \otimes b') \big) = e_i b \otimes \sigma_\mu b' \in \mathcal{B}_w(\lambda) \times \mathcal{B}_{ww_0}(-w_0\mu) \subseteq \mathcal{M}(\lambda,-w_0\mu) . \]
	Now suppose that $\varepsilon_i(b) \leq \varphi_i(b') = \varepsilon_i( \sigma_\mu b' )$ and that $e_i b' \neq 0$.
	If $\varepsilon_i( \sigma_\mu b' ) \neq 0$, then by the extremality of Demazure crystals (see Remark \ref{rem:extremality}), we have $f_i \sigma_\mu b' \in \mathcal{B}_{ww_0}(-w_0\mu)$, and therefore
	\[ \tau_{\lambda,\mu}\big( e_i(b \otimes b') \big) = b \otimes \sigma_\mu( e_i b') = b \otimes f_i \sigma_\mu b' \in \mathcal{B}_w(\lambda) \times \mathcal{B}_{ww_0}(-w_0\mu) \subseteq \mathcal{M}(\lambda,-w_0\mu) . \]
	If $\varepsilon_i( \sigma_\mu b' ) = 0$ then $\varepsilon_i(b) = 0$, and so $b \in \mathcal{A}_w(\lambda)$ implies $w < s_i w$ (by Lemma \ref{lem:atom_raising_zero}) and $ww_0 > s_i w w_0$.
	Again by the extremality of Demazure crystals, we have $f_i \sigma_\mu b' \in \mathcal{B}_{ww_0}(-w_0\mu)$, and we conclude as before that $\tau_{\lambda,\mu}\big( e_i(b \otimes b') \big) = b \otimes f_i \sigma_\mu b' \in \mathcal{M}(\lambda,-w_0\mu) .$
\end{proof}

\begin{Corollary} \label{cor:main}
    For $\lambda,\mu \in X^+$, we have $\mathcal{M}(\lambda,-w_0\mu) = \tau_{\lambda,\mu}\big( \mathcal{C}(\lambda,\mu) \big)$.
\end{Corollary}
\begin{proof}
    The inclusion $\tau_{\lambda,\mu}\big( \mathcal{C}(\lambda,\mu) \big) \subseteq \mathcal{M}(\lambda,-w_0\mu)$
    was already established in Proposition \ref{prop:CinM}.
	To prove the reverse inclusion, let $b \in \mathcal{B}(\lambda)$ and $b' \in \mathcal{B}(\mu)$ such that $\tau_{\lambda,\mu}(b \otimes b') \in \mathcal{M}(\lambda,-w_0\mu)$.
	We prove by induction on the height $r = \mathrm{ht}( \lambda+\mu - \mathrm{wt}( b \otimes b' ) )$ that $b \otimes b' \in \mathcal{C}(\lambda,\mu)$.%
    \footnote{Recall that the height of a weight $\gamma = \sum_{i\in I} c_i \alpha_i$ is the sum of the coefficients $\mathrm{ht}(\gamma) = \sum_{i\in I} c_i$.}
    
	If $r = 0$, then $b \otimes b' = b_\lambda \otimes b_\mu \in \mathcal{C}(\lambda,\mu)$.
	If $r>0$, then $b \otimes b' \neq b_\lambda \otimes b_\mu$, and Proposition \ref{prop:M_unique_maximal_vector} implies that $e_i ( b \otimes b' ) \neq 0$ for some $i \in I$.
	By Proposition \ref{prop:M_raising_operators}, we further have $\tau_{\lambda,\mu}( e_i(b \otimes b') ) \in \mathcal{M}(\lambda,-w_0\mu)$, and therefore $e_i (b \otimes b') \in \mathcal{C}(\lambda,\mu)$ by induction.
	The vectors $b \otimes b'$ and $e_i(b \otimes b')$ clearly belong to the same connected component of $\mathcal{B}(\lambda) \otimes \mathcal{B}(\mu)$, and so we conclude that $b \otimes b' \in \mathcal{C}(\lambda,\mu)$.
	The claim follows because $\tau_{\lambda,\mu}$ is bijective.
\end{proof}

\begin{Example}
\Yboxdim{8pt}
\Yscalefactor{.75}
\Yvcentermath1
	For $G = \SL_3(\C)$, we identify the set of dominant weights with the set of partitions with at most two parts (see Section \ref{sec:keys} below).
    The simple $G$-modules of highest weights $\lambda = (1)$ and $-w_0\lambda = (1,1)$ are the vector representation $L(\lambda) \cong \C^3$ and its dual, and the corresponding crystals are given by
    \[ \mathcal{B}(\lambda) = \begin{tikzpicture}[baseline={([yshift=-.5ex]current bounding box.center)}]
	\node[lab] (av1) at (0,0) {$\onebox{1}$};
	\node[lab] (av2) at (1.2,0) {$\onebox{2}$};
	\node[lab] (av3) at (2.4,0) {$\onebox{3}$};
	\draw[fa] (av1) -- (av2);
	\draw[fb] (av2) -- (av3);
	\end{tikzpicture} , \hspace{2cm} \mathcal{B}(-w_0\lambda) = \begin{tikzpicture}[baseline={([yshift=-.5ex]current bounding box.center)}]
	\node[lab] (av1) at (0,0) {$\twobox{2}{3}$};
	\node[lab] (av2) at (1.2,0) {$\twobox{1}{3}$};
	\node[lab] (av3) at (2.4,0) {$\twobox{1}{2}$};
	\draw[fa] (av2) -- (av1);
	\draw[fb] (av3) -- (av2);
	\end{tikzpicture} , \]
    with red arrows corresponding to $\color{fone} f_1$ and blue arrows corresponding to $\color{ftwo} f_2$.
    Writing $s = s_1$ and $t = s_2$ for the simple reflections, one obtains the following Demazure crystals:
    \begin{align*}
		\mathcal{B}_e(\lambda) = \mathcal{B}_t(\lambda) & = \begin{tikzpicture}[baseline={([yshift=-.5ex]current bounding box.center)}] \node at (0,0) {$\onebox{1}$}; \end{tikzpicture} , \qquad
		&\mathcal{B}_{sts}(-w_0\lambda) = \mathcal{B}_{st}(-w_0\lambda) & = \begin{tikzpicture}[baseline={([yshift=-.5ex]current bounding box.center)}]
		\node (b12) at (2.4,0) {$\twobox{1}{2}$};
		\node (b13) at (1.2,0) {$\twobox{1}{3}$};
		\node (b23) at (0,0) {$\twobox{2}{3}$};
		\draw[fb] (b12) -- (b13);
		\draw[fa] (b13) -- (b23);
		\end{tikzpicture} , \\
		\mathcal{B}_s(\lambda) = \mathcal{B}_{st}(\lambda) & = \begin{tikzpicture}[baseline={([yshift=-.5ex]current bounding box.center)}]
		\node (b1) at (0,0) {$\onebox{1}$};
		\node (b2) at (1.2,0) {$\onebox{2}$};
		\draw[fa] (b1) -- (b2);
		\end{tikzpicture} , \qquad
		& \mathcal{B}_{ts}(-w_0\lambda) = \mathcal{B}_t(-w_0\lambda) & = \begin{tikzpicture}[baseline={([yshift=-.5ex]current bounding box.center)}]
		\node (b12) at (2.4,0) {\twobox{1}{2}};
		\node (b13) at (1.2,0) {\twobox{1}{3}};
		\node at (0,0) {\phantom{\twobox{1}{2}}};
		\draw[fb] (b12) -- (b13);
		\end{tikzpicture} , \\
		\mathcal{B}_{ts}(\lambda) = \mathcal{B}_{sts}(\lambda) & = \begin{tikzpicture}[baseline={([yshift=-.5ex]current bounding box.center)}]
		\node (b1) at (0,0) {$\onebox{1}$};
		\node (b2) at (1.2,0) {$\onebox{2}$};
		\node (b3) at (2.4,0) {$\onebox{2}$};
		\draw[fa] (b1) -- (b2);
		\draw[fb] (b2) -- (b3);
		\end{tikzpicture} , \qquad 
		& \mathcal{B}_s(-w_0\lambda) = \mathcal{B}_e(-w_0\lambda) & = \begin{tikzpicture}[baseline={([yshift=-.5ex]current bounding box.center)}]
		\node at (2.4,0) {\twobox{1}{2}};
		\node at (0,0) {\phantom{\twobox{1}{2}}};
		\end{tikzpicture} .
	\end{align*}
    We display below the tensor product crystal $\mathcal{B}(\lambda) \otimes \mathcal{B}(\lambda)$ (computed using \eqref{eq:Kashiwara_tensor_product}) and the $G \times G$-crystal $\mathcal{B}(\lambda) \times \mathcal{B}(-w_0\lambda)$, with its subsets of the form $\mathcal{B}_w(\lambda) \times \mathcal{B}_{ww_0}(-w_0\lambda)$ highlighted for all $w \in W$.
    (On the right hand side, we only draw the arrows in $\mathcal{M}(\lambda,-w_0\lambda)$.)
	\[  \begin{tikzpicture}[baseline=(current bounding box.center)]
	\node[lab] (1r) at (0,1) {$\onebox{1}$};
	\node[lab] (2r) at (2,1) {$\onebox{2}$};
	\node[lab] (3r) at (4,1) {$\onebox{3}$};
	\draw[fa] (1r) -- (2r);
	\draw[fb] (2r) -- (3r);

	\node[lab] (1l) at (-1.2,0) {$\onebox{1}$};
	\node[lab] (2l) at (-1.2,-1.2) {$\onebox{2}$};
	\node[lab] (3l) at (-1.2,-2.4) {$\onebox{3}$};
	\draw[fa] (1l) -- (2l);
	\draw[fb] (2l) -- (3l);
	
	\node at (-1.2,1) {$\otimes$};
	
	\draw[very thin] (-.8,-2.7) -- (-.8,.5) -- (4.6,.5);
	
	\node[lab] (11) at (0,0) {$\onebox{1} \otimes \onebox{1}$};
	\node[lab] (12) at (2,0) {$\onebox{1} \otimes \onebox{2}$};
	\node[lab] (13) at (4,0) {$\onebox{1} \otimes \onebox{3}$};
	\node[lab] (21) at (0,-1.2) {$\onebox{1} \otimes \onebox{1}$};
	\node[lab] (22) at (2,-1.2) {$\onebox{1} \otimes \onebox{2}$};
	\node[lab] (23) at (4,-1.2) {$\onebox{1} \otimes \onebox{3}$};
	\node[lab] (31) at (0,-2.4) {$\onebox{1} \otimes \onebox{1}$};
	\node[lab] (32) at (2,-2.4) {$\onebox{1} \otimes \onebox{2}$};
	\node[lab] (33) at (4,-2.4) {$\onebox{1} \otimes \onebox{3}$};
	\draw[fa] (11) -- (12);
	\draw[fb] (12) -- (13);
	\draw[fa] (12) -- (22);
	\draw[fa] (13) -- (23);
	\draw[fb] (22) -- (23);
	\draw[fb] (23) -- (33);
	
	\draw[fb] (21) -- (31);
	\draw[fa] (31) -- (32);
	\end{tikzpicture}
	\hspace{1cm}
	\begin{tikzpicture}[baseline=(current bounding box.center)]
	
	\node[lab] (23r) at (0,1.3) {$\twobox{2}{3}$};
	\node[lab] (13r) at (2,1.3) {$\twobox{1}{3}$};
	\node[lab] (12r) at (4,1.3) {$\twobox{1}{2}$};
	\draw[fa] (13r) -- (23r);
	\draw[fb] (12r) -- (13r);
	
	\node[lab] (1l) at (-1.2,0) {$\onebox{1}$};
	\node[lab] (2l) at (-1.2,-1.5) {$\onebox{2}$};
	\node[lab] (3l) at (-1.2,-3) {$\onebox{3}$};
	\draw[fa] (1l) -- (2l);
	\draw[fb] (2l) -- (3l);
	
	\node at (-1.2,1.3) {$\times$};
	
	\draw[very thin] (-.8,-3.5) -- (-.8,.8) -- (4.8,.8);
	
	\node[lab] (11) at (0,0) {$\onebox{1} \otimes \twobox{2}{3}$};
	\node[lab] (12) at (2,0) {$\onebox{1} \otimes \twobox{1}{3}$};
	\node[lab] (13) at (4,0) {$\onebox{1} \otimes \twobox{1}{2}$};
	\node[lab] (21) at (0,-1.5) {$\onebox{1} \otimes \twobox{2}{3}$};
	\node[lab] (22) at (2,-1.5) {$\onebox{1} \otimes \twobox{1}{3}$};
	\node[lab] (23) at (4,-1.5) {$\onebox{1} \otimes \twobox{1}{2}$};
	\node[lab] (31) at (0,-3) {$\onebox{1} \otimes \twobox{2}{3}$};
	\node[lab] (32) at (2,-3) {$\onebox{1} \otimes \twobox{1}{3}$};
	\node[lab] (33) at (4,-3) {$\onebox{1} \otimes \twobox{1}{2}$};
	\draw[fa] (12) -- (11);
	\draw[fb] (13) -- (12);
	\draw[fa] (12) -- (22);
	\draw[fa] (13) -- (23);
	\draw[fb] (23) -- (22);
	\draw[fb] (23) -- (33);

	\draw[rounded corners, red!60!black] (-.7,.5) rectangle (5,-.5);
	\draw[rounded corners, blue!60!black] (1,.6) rectangle (4.9,-2.1);
	\draw[rounded corners, green!50!black] (3,.7) rectangle (4.8,-3.6);
	
	\node[text=red!60!black] at (6.5,.2) {\scriptsize $\mathcal{B}_e(\lambda) \times \mathcal{B}_{sts}(-w_0\lambda)$};
	\node[text=red!60!black] at (6.5,-.2) {\scriptsize $\mathcal{B}_t(\lambda) \times \mathcal{B}_{st}(-w_0\lambda)$};
	
	\node[text=blue!60!black] at (6.4,-1.3) {\scriptsize $\mathcal{B}_s(\lambda) \times \mathcal{B}_{ts}(-w_0\lambda)$};
	\node[text=blue!60!black] at (6.4,-1.7) {\scriptsize $\mathcal{B}_{st}(\lambda) \times \mathcal{B}_t(-w_0\lambda)$};
	
	\node[text=green!50!black] at (6.3,-2.8) {\scriptsize $\mathcal{B}_{ts}(\lambda) \times \mathcal{B}_s(-w_0\lambda)$};
	\node[text=green!50!black] at (6.3,-3.2) {\scriptsize $\mathcal{B}_{sts}(\lambda) \times \mathcal{B}_e(-w_0\lambda)$};
	\end{tikzpicture} \]
	One easily verifies that the connected component of $\onebox{1} \otimes \onebox{1}$ on the left hand side identifies with the union of the highlighted subsets on the right hand side under the map $\tau_{\lambda,\lambda}$.
\end{Example}

\subsection{The plactic monoid and Demazure keys}
\label{subsec:plactic_keys}

The \emph{plactic monoid} for $G$ is
\[ \mathcal{P}\ell_G \coloneqq \bigsqcup_{\lambda \in X^+} \mathcal{B}(\lambda) , \]
with product defined as follows:
For $\lambda,\mu \in X^+$ with $b \in \mathcal{B}(\lambda)$ and $b' \in \mathcal{B}(\mu)$, there is a unique $\nu \in X^+$ such that the connected component of $b \otimes b'$ in $\mathcal{B}(\lambda) \otimes \mathcal{B}(\mu)$ is isomorphic to $\mathcal{B}(\nu)$.
We define $b * b' \in \mathcal{B}(\nu)$ as the image of $b \otimes b'$ under the unique isomorphism between the connected component of $b \otimes b'$ and $\mathcal{B}(\nu)$.
Then the highest weight component of $\mathcal{B}(\lambda) \otimes \mathcal{B}(\mu)$ can be described via
\[ b \otimes b' \in \mathcal{C}(\lambda+\mu) \quad \Longleftrightarrow \quad b * b' \in \mathcal{B}(\lambda+\mu) . \]
The \emph{Demazure key} of $b \in \mathcal{B}(\lambda)$ is the unique element $\mathrm{key}(b) \in W$ with $b \in \mathcal{A}_{\mathrm{key}(b)}(\lambda)$.
Note that
\[ \mathcal{M}(\lambda,\mu) = \bigcup_{w \in W} \mathcal{B}_w(\lambda) \times \mathcal{B}_{ww_0}(\mu) = \bigsqcup_{w \in W} \mathcal{A}_w(\lambda) \times \mathcal{B}_{ww_0}(\mu) = \bigsqcup_{\substack{ w \in W \\ u \leq ww_0 }} \mathcal{A}_w(\lambda) \times \mathcal{A}_u(\mu) , \]
and therefore $b \otimes b' \in \mathcal{M}(\lambda,\mu)$ if and only if $\mathrm{key}(b') \leq \mathrm{key}(b) w_0$.
Combining these observations, we can restate Theorem \ref{thm:main} as
\begin{equation} \label{eq:plactic_key}
    b * b' \in \mathcal{B}(\lambda+\mu) \quad \Longleftrightarrow \quad \mathrm{key}(\sigma_\mu b') \leq \mathrm{key}( b ) w_0 .
\end{equation}
This recovers and generalizes results of Lascoux--Schützenberger \cite{LascouxSchuetzenbergerKeys} for $G = \mathrm{SL}_n(\C)$, as explained in more detail below.

\section{Type \texorpdfstring{$\mathsf{A}$}{A} comparison with the combinatorics of Lascoux--Schützenberger's keys}
\label{sec:keys}

In this section we take $G = \mathrm{SL}_n(\C)$ and explain how Theorem~\ref{thm:main} specialises to a criterion of Lascoux--Schützenberger \cite{LascouxSchuetzenbergerKeys} on semistandard Young tableaux.
In this setting, $X^+$ is identified with the set of partitions with at most $n-1$ parts, and $W$ is the symmetric group $S_n$.
The fundamental dominant weights are the partitions $\varpi_i = (1,\ldots,1,0,\ldots,0)$ with $i$ parts equal to $1$, for $1 \leq i \leq n-1$.

Now,  for $\lambda \in X^+$, we realize $\mathcal{B}(\lambda)$ as the set of semistandard Young tableaux of shape $\lambda$ with entries in $\{1,\dots,n\}$, with the crystal structure of \cite{KashiwaraNakashima},
and the weight of a tableau is simply its content.
For a tableau $T \in \mathcal{B}(\lambda)$, we also write $\lambda = \mathrm{shape}(T)$.

\subsection{Key tableaux}
\label{subsec:keytableaux}

A \emph{key tableau} of shape $\lambda$ is a semistandard Young tableau of shape $\lambda$ whose columns $C_1,\ldots, C_r$ (listed from left to right) are nested, that is, $C_{i+1}\subseteq C_i$ for all $1\leq i \leq r-1$ (regarding each column as a subset of $\{1,\dots,n\}$). 
For $w \in W$, the unique tableau of weight $w\lambda$ in $\mathcal{B}(\lambda)$ is a key tableau, denoted $T_{w\lambda}$.
In fact, every key tableau of shape $\lambda$ is of this form, and we obtain a bijection
\[ \kappa_\lambda \colon W / W_\lambda \longrightarrow \{ \text{key tableaux of shape } \lambda \} , \qquad w W_\lambda \longmapsto T_{w\lambda} . \]
For key tableaux $K, K'$ of the same shape $\lambda$, we write $K \leq K'$ if $K$ is entrywise smaller than or equal to $K'$.
This partial order matches the Bruhat order on $W / W_\lambda$ by \cite[(2.13)]{LascouxSchuetzenbergerKeys}, in that $K \leq K'$ if and only if $\kappa_\lambda^{-1}(K) \leq \kappa_\lambda^{-1}(K')$.

Moreover, to every tableau $T$ of shape $\lambda$, one associates two key tableaux $K_+(T)$ and $K_-(T)$ of shape $\lambda$, called the \emph{right key} and the \emph{left key} of $T$, respectively.
We refer to \cite{LascouxSchuetzenbergerKeys} for the definition
and to \cite{Willis2013} for a direct algorithm for computing $K_\pm(T)$.

Right and left keys provide a combinatorial description of the Demazure crystals and Demazure atoms in type $\mathsf{A}$.
More precisely, we have
\begin{equation} \label{eq:LS_Demazure}
    \mathcal{B}_w(\lambda) = \{ T \in \mathcal{B}(\lambda) \mid K_+(T) \leq T_{w\lambda} \}
     \qquad \text{for all } w \in W,
\end{equation}
and similarly
\begin{equation} \label{eq:LS_opposite_Demazure}
    \sigma_{-w_0\mu}\big( \mathcal{B}_{ww_0}(-w_0\mu) \big) = \{ T' \in \mathcal{B}(\mu) \mid T_{w\mu} \leq K_-(T') \}
     \qquad \text{for all } w \in W,
\end{equation}
see \cite[Section 2.3]{AzenhasGobetLecouvey_Cauchy_kernel_crystals}.
Recalling the definition of Demazure atoms from \eqref{eq:atom_def} and of Demazure keys from Subsection \ref{subsec:plactic_keys}, this implies that
\begin{align*}
    K_+(T) & = \kappa_\lambda\big( \mathrm{key}(T) W_\lambda \big) , \\
    K_-(T') & = \kappa_\mu\big( \mathrm{key}( \sigma_\mu T' ) w_0 W_\mu \big)
\end{align*}
for all $T \in \mathcal{B}(\lambda)$ and $T' \in \mathcal{B}(\mu)$.
Now for key tableaux $K$ of shape $\lambda$ and $K'$ of shape $\mu$, let us write $K \preceq K'$ if there is an element $w \in W$ with $\kappa_\lambda^{-1}(K) \leq w W_\lambda$ in $W/W_\lambda$ and $w W_\mu \leq \kappa_\mu^{-1}(K')$ in $W/W_\mu$.
Note that $\mathrm{key}(T)$ is minimal in its $W_\lambda$-coset for all $T \in \mathcal{B}(\lambda)$, whereas $\mathrm{key}(\sigma_\mu T') w_0$ is maximal in its $W_\mu$ coset for all $T' \in \mathcal{B}(\mu)$, since $\mathrm{key}(\sigma_\mu T')$ is minimal in its $W_{-w_0\mu}$-coset and $W_{-w_0\mu} = w_0 W_\mu w_0$.
Therefore, if there exists an element $w \in W$ with $\mathrm{key}(T) W_\lambda \leq w W_\lambda$ and $w W_\mu \leq \mathrm{key}( \sigma_\mu T' ) w_0 W_\mu$, then it follows that $\mathrm{key}(T) \leq w \leq \mathrm{key}( \sigma_\mu T' ) w_0$.
Conversely, if $\mathrm{key}(T) \leq \mathrm{key}( \sigma_\mu T' ) w_0$, then there exists an element $w \in W$ with $\mathrm{key}(T) W_\lambda \leq w W_\lambda$ and $w W_\mu \leq \mathrm{key}( \sigma_\mu T' ) w_0 W_\mu$ (take $w = \mathrm{key}(T)$).
This shows that
\[ K_+(T) \preceq K_-(T') \quad \Longleftrightarrow \quad \mathrm{key}(T) \leq \mathrm{key}( \sigma_\mu T' ) w_0 \quad \Longleftrightarrow \quad \mathrm{key}( \sigma_\mu T' ) \leq \mathrm{key}(T) w_0 . \]
Thus, we can reformulate \eqref{eq:plactic_key} as
\begin{equation}
\label{eq:shape_keys}
    \mathrm{shape}(T * T') = \lambda + \mu \quad \Longleftrightarrow \quad K_+(T) \preceq K_-(T') .
\end{equation}

\subsection{Comparison with Lascoux and Schützenberger's results}

In \cite{LascouxSchuetzenbergerKeys},
a purely combinatorial description of the relationship $K_+(T) \preceq K_-(T')$ is given, namely by the following condition:
for every column $C=\{c_1<\cdots<c_a\}$ of $K_+(T)$ and every column $D=\{d_1<\cdots<d_b\}$ of $K_-(T')$, either 
$a\geq b $ and $c_i\leq d_i$ for all $1\leq i\leq b$, 
or
$a \leq b$ and $c_i\leq d_{i+b-a}$ for all $1\leq i\leq a$.
With this description in hand, Lascoux and Schützenberger \cite[Theorem~2.10]{LascouxSchuetzenbergerKeys}
give a direct combinatorial proof of (\ref{eq:shape_keys}).

\subsection{The isomorphism \texorpdfstring{$\psi_{\lambda,\mu}$}{} 
and the combinatorial \texorpdfstring{$R$}{R}-matrix}
\label{subsec:Rmatrix}

For tableaux $T \in \mathcal{B}(\lambda)$ and $T' \in \mathcal{B}(\mu)$ with $T \otimes T' \in \mathcal{C}(\lambda,\mu)$, we have seen in Subsection \ref{subsec:plactic_keys} that the isomorphism
\[ \psi_{\lambda,\mu}^{-1} \colon 
\mathcal{C}(\lambda,\mu)\longrightarrow \mathcal{B}(\lambda+\mu) \]
is realized by plactic multiplication $T \otimes T' \mapsto T * T'$.
It turns out that $T * T'$ can be efficiently computed by ``exchanging'' adjacent columns, as follows.
For $1\leq a,b\leq n-1$, the crystal $\mathcal{B}(\varpi_a) \otimes \mathcal{B}(\varpi_b)$ is multiplicity free, so there is a unique crystal isomorphism
\[ R \colon \mathcal{B}(\varpi_a) \otimes \mathcal{B}(\varpi_b) \xrightarrow{\ \sim\ } \mathcal{B}(\varpi_b) \otimes \mathcal{B}(\varpi_a) , \]
called the \emph{combinatorial $R$-matrix}.
On the highest weight component $\mathcal{C}(\varpi_a,\varpi_b)$, it is given by the following rule, see \cite[Rule~3.10]{NakayashikiYamada}.

Suppose that $a < b$ and let $C = \{c_1 < \cdots < c_a\}$ and $D = \{d_1 < \cdots < d_b\}$ be two columns (i.e.\ semistandard Young tableaux of shapes $\varpi_a$ and $\varpi_b$).
\footnote{There is a similar rule in the case $a \geq b$, but we will not need it here.}
We have seen that $C \otimes D \in \mathcal{C}(\varpi_a,\varpi_b)$ if and only if $c_i \leq d_{i+b-a}$ for $1 \leq i \leq a$. 
Then 
\begin{equation}\label{Rmat}
R(C \otimes D) = E \otimes F
\end{equation}
where $E$ is obtained from $D$ by replacing, for $i = 1, \dots, a$ in this order, the topmost not yet replaced entry of $D$ that is $\geq c_i$ by $c_i$, and $F$ is the column containing the $a$ entries of $D$ that have been replaced.

Now, if $T$ and $T'$ have columns $C_1,\ldots, C_r$ and $D_1,\ldots, D_s$ respectively, 
one can apply this procedure repeatedly on
$C_1\otimes\cdots\otimes C_r \otimes D_1\otimes\cdots\otimes D_s$
until column lengths are non-increasing.
Since consecutive sub-tensors of an element of a highest weight component lie in highest weight components, 
every exchanged pair lies in the highest weight component of its two-column crystal,
and by uniqueness of connected crystal isomorphisms, the result does not depend on the order of the exchanges, 
and the final sequence of columns is $\psi_{\lambda,\mu}^{-1}(T \otimes T')=T * T'$.

\begin{Remark}
    We stress that the above procedure for computing the plactic product $T * T'$ is only valid for semistandard Young tableaux $T \in \mathcal{B}(\lambda)$ and $T' \in \mathcal{B}(\mu)$ with $\mathrm{shape}(T * T' ) = \lambda+\mu$.
    In this case, an advantage of this procedure over others (such as row insertion or the jeu de taquin algorithm) is that it is local (only modifying two columns in every step) and that it obviously results in a tableau of shape $\lambda+\mu$ (because the multiset of column lengths does not change).
\end{Remark}

\Yboxdim{8pt}
\Yscalefactor{.75}
\Yvcentermath1
\begin{Example}
Let $n = 4$, $\lambda = (3,1)$, $\mu = (2,1)$ so that $\lambda+\mu = (5,2)$, and
\[ T = \gyoung(123,3) , \qquad T' = \gyoung(24,4). \]
The sequence of columns is
\[ C_1= \gyoung(1,3)\ \ C_2=\gyoung(2)\ \ C_3=\gyoung(3)\ \ D_1=\gyoung(2,4)\ \ D_2=\gyoung(4) . \]
We apply the local rule to $(C_3,D_1)$: 
the $3$ replaces the topmost entry $\geq 3$ of $\gyoung(2,4)$, namely $4$, giving $\gyoung(2:;4,3)$.\\
We now apply the local rule to the pair $\left(C_2\, , \,\gyoung(2,3)\right)$: the $2$ replaces the $2$, giving $\gyoung(2:;2,3)$.\\
The resulting sequence of columns is
\[ \gyoung(1:;2:;2:;4:;4,3:;3) . \]
The lengths of these columns are weakly decreasing, so we are done, and
\[ T * T' = \gyoung(12244,33). \]
\end{Example}

\section{A character formula of Brion--Polo}
\label{sec:BrionPolo}

The main result of this article (Theorem \ref{thm:main}) is motivated by a character formula of Brion--Polo \cite{BrionPoloLargeSchubert}, which compares the character of an irreducible $G$-module with the character of a Schubert bimodule (see \eqref{eq:BrionPolo_character_formula} below).
Following the conventions of \cite{BrionPoloLargeSchubert}, we assume in this section that $G$ is semisimple.
Every weight $\lambda \in X$ gives rise to a line bundle $\mathcal{L}_\lambda$ on the flag variety $G/B$, and the irreducible $G$-modules can be constructed as global sections $L(\lambda) = H^0( G/B , \mathcal{L}_\lambda )$ for $\lambda \in X^+$ by the Borel--Weil theorem.
The Schubert varieties are the closures of $B$-orbits $X_w = \overline{B w B / B} \subseteq G/B$ for $w \in W$, and we consider the union of products of Schubert varieties
\[ \mathcal{X} \coloneqq \bigcup_{w \in W} X_w \times X_{ww_0} \subseteq G/B \times G/B . \]
For $\lambda,\mu \in X^+$, the global sections
\[ M(\lambda,\mu) \coloneqq H^0( \mathcal{X} , \mathcal{L}_\lambda \boxtimes \mathcal{L}_\mu ) \]
form a $B \times B$-module.
As the notation suggests, the character of $M(\lambda,\mu)$ (as a $T \times T$-module) coincides with the character of the Schubert bi-crystal $\mathcal{M}(\lambda,\mu)$.

\begin{Lemma}
    For $\lambda,\mu \in X^+$, we have $\mathrm{ch} \, M(\lambda,\mu) = \mathrm{ch} \, \mathcal{M}(\lambda,\mu)$.
\end{Lemma}
\begin{proof}
    For $\nu \in X$, consider the $B$-modules $P(\nu)$ (called a \emph{dual Joseph module}) and $Q(\nu)$ (called a \emph{relative Schubert module}) as in \cite[Section 1.3]{vanderKallen_longest_weight}.
    Arguing as in the proof of \cite[Theorem 11]{BrionPoloLargeSchubert}, one sees that $M(\lambda,\mu)$ has a filtration by $B \times B$-sumodules with associated graded
    \[ \mathrm{gr} \, M(\lambda,\mu) = \bigoplus_{w \in W^\lambda} Q(w\lambda) \boxtimes P(ww_0\mu) , \]
    where $W^\lambda$ denotes the set of minimal coset representatives for $W / W_\lambda$.
    Since
    \[ \mathcal{M}(\lambda,\mu) = \bigsqcup_{w \in W^\lambda} \mathcal{A}_w(\lambda) \times \mathcal{B}_{ww_0}(\lambda) , \]
    it now suffices to show that $\mathrm{ch} \, P(ww_0 \mu) = \mathrm{ch} \, \mathcal{B}_{ww_0}(\mu)$ and $\mathrm{ch} \, Q(w\lambda) = \mathrm{ch} \, \mathcal{A}_w(\lambda)$ for all $w \in W^\lambda$.
    
    The characters of dual Joseph modules are given by the Demazure character formula by \cite[Proposition II.14.18]{Jantzen}, and so $\mathrm{ch} \, P(ww_0\mu) = \mathrm{ch} \, \mathcal{B}_{ww_0}(\mu)$ by \cite[Introduction]{Kashiwara_crystal_Demazure}.
    Furthermore, $P(w\lambda)$ has a filtration by $B$-submodules with associated graded
    \[ \mathrm{gr} \, P(w\lambda) = \bigoplus_{\substack{u \in W^\lambda \\ u \leq w}} Q(u\lambda) \]
    by \cite[Proposition 2.3.11]{vanderKallen_Frobenius_splitting_Bmodules}, and since
    \[ \mathcal{B}_w(\lambda) = \bigsqcup_{\substack{u \in W^\lambda \\ u \leq w}} \mathcal{A}_u(\lambda) , \]
    it follows that $\mathrm{ch} \, Q(w\lambda) = \mathrm{ch} \, \mathcal{A}_w(\lambda)$, as required.
\end{proof}

Now Brion--Polo show in \cite[Theorem 16]{BrionPoloLargeSchubert} that the diagonal $\Delta(G/B) \subseteq G/B \times G/B$ flatly and $T$-equivariantly degenerates to the union of products
\[ \mathcal{X}' = \bigcup_{w \in W} X_w \times X^w \subseteq G/B \times G/B , \]
where $X^w = \overline{B^- w B / B}$ is an opposite Schubert variety and $B^- \subseteq G$ is the Borel subgroup corresponding to the negative roots $-\Phi^+$.
As a corollary \cite[Corollary 19]{BrionPoloLargeSchubert}, they obtain the character formula
\begin{equation} \label{eq:BrionPolo_character_formula}
    \mathrm{ch} \, L(\lambda+\mu) = \mathrm{ch} \, M(\lambda,\mu)(t,t^{-1}) ,
\end{equation}
where $\mathrm{ch} \, M(\lambda,\mu)(t,t^{-1})$ is the character of $M(\lambda,\mu)$ with respect to the torus $\{ (t,t^{-1}) \mid t \in T \} \subseteq T \times T$.
Theorem \ref{thm:main} provides a crystal lift and a new independent proof of the character formula \eqref{eq:BrionPolo_character_formula}.

\bibliographystyle{alpha}
\bibliography{Schubert_bicrystal}

\begin{thebibliography}{ADG24}

\bibitem[ADG24]{AssafDranowskiGonzales_extremal_Demazure}
Sami Assaf, Anne Dranowski, and Nicolle Gonz{\'a}lez.
\newblock Extremal tensor products of {Demazure} crystals.
\newblock {\em Algebr. Represent. Theory}, 27(1):627--638, 2024.

\bibitem[AGL24]{AzenhasGobetLecouvey_Cauchy_kernel_crystals}
Olga Azenhas, Thomas Gobet, and Cédric Lecouvey.
\newblock Nonsymmetric cauchy kernel, crystals and last passage percolation.
\newblock {\em Tunisian Journal of Mathematics}, 6(2):249–297, 2024.

\bibitem[Arm25]{Armon_atom_positivity}
Sam Armon.
\newblock Extremal subsets and atom-positivity.
\newblock {\em S\'{e}m. Lothar. Combin.}, 92:Art. B92b, 18, 2025.

\bibitem[BP00]{BrionPoloLargeSchubert}
Michel Brion and Patrick Polo.
\newblock Large {S}chubert varieties.
\newblock {\em Represent. Theory}, 4:97--126, 2000.

\bibitem[BS17]{BumpSchillingCrystalBases}
Daniel Bump and Anne Schilling.
\newblock {\em Crystal bases. {Representations} and combinatorics}.
\newblock Hackensack, NJ: World Scientific, 2017.

\bibitem[Jan03]{Jantzen}
J.~C. Jantzen.
\newblock {\em Representations of algebraic groups}, volume 107 of {\em
  Mathematical Surveys and Monographs}.
\newblock American Mathematical Society, Providence, RI, second edition, 2003.

\bibitem[Kas91]{KashiwaraCrystalBasesEnveloping}
Masaki Kashiwara.
\newblock On crystal bases of the {{\(q\)}}-analogue of universal enveloping
  algebras.
\newblock {\em Duke Math. J.}, 63(2):465--516, 1991.

\bibitem[Kas93]{Kashiwara_crystal_Demazure}
Masaki Kashiwara.
\newblock The crystal base and {L}ittelmann's refined {D}emazure character
  formula.
\newblock {\em Duke Math. J.}, 71(3):839--858, 1993.

\bibitem[KN94]{KashiwaraNakashima}
Masaki Kashiwara and Toshiki Nakashima.
\newblock Crystal graphs for representations of the {$q$}-analogue of classical
  {L}ie algebras.
\newblock {\em J. Algebra}, 165(2):295--345, 1994.

\bibitem[LS90]{LascouxSchuetzenbergerKeys}
Alain Lascoux and Marcel-Paul Sch{\"u}tzenberger.
\newblock Keys \& standard bases.
\newblock Invariant theory and tableaux, {Proc}. {Workshop}, {Minneapolis}/{MN}
  ({USA}) 1988, {IMA} {Vol}. {Math}. {Appl}. 19, 125-144 (1990)., 1990.

\bibitem[NY97]{NakayashikiYamada}
Atsushi Nakayashiki and Yasuhiko Yamada.
\newblock Kostka polynomials and energy functions in solvable lattice models.
\newblock {\em Selecta Math. (N.S.)}, 3(4):547--599, 1997.

\bibitem[vdK89]{vanderKallen_longest_weight}
Wilberd van~der Kallen.
\newblock Longest weight vectors and excellent filtrations.
\newblock {\em Math. Z.}, 201(1):19--31, 1989.

\bibitem[vdK93]{vanderKallen_Frobenius_splitting_Bmodules}
Wilberd van~der Kallen.
\newblock {\em Lectures on {Frobenius} splittings and {{\(B\)}}-modules},
  volume~84 of {\em Lect. Math. Phys., Math., Tata Inst. Fundam. Res.}
\newblock Bombay: Tata Institute of Fundamental Research; Berlin:
  Springer-Verlag, 1993.

\bibitem[Wil13]{Willis2013}
M.~J. Willis.
\newblock A direct way to find the right key of a semistandard young tableau.
\newblock {\em Annals of Combinatorics}, 17(2):393--400, 2013.

\end{thebibliography}

\end{document}